\documentclass[a4paper]{article}
\usepackage{amsfonts,amsthm,amsmath,graphicx}
\usepackage{color}
\definecolor{linkcolor}{rgb}{0,0,0.85}
\usepackage{hyperref}
 \hypersetup{
     colorlinks=true,
     citecolor=linkcolor,
     linkcolor=linkcolor,}
\newcommand{\eps}{\varepsilon}

\newcommand{\R}{\mathbb{R}}
\newcommand{\C}{\mathbb{C}}

\newcommand{\Id}{\mathrm{Id}}
\newcommand{\SO}{\mathrm{SO}}
\newcommand{\OO}{\mathrm{O}}

\newtheorem{theorem}{Theorem}[section]  
\newtheorem{lemma}[theorem]{Lemma}  
\newtheorem{remark}[theorem]{Remark}

\newcommand{\dist}{{\rm dist}}
\newcommand{\diag}{{\rm diag}}
\newcommand{\cof}{\mathop{\rm cof}}
\newcommand{\Tr}{\mathop{\rm Tr}}
\numberwithin{equation}{section}
 \title{Polyconvex energy densities\\ with generic elastic constants}
\author{Sergio Conti$^1$, Martin Lenz$^2$ and Barbara Zwicknagl$^3$\\[2mm]
\em\normalsize
$^1$ Universit\"at  Bonn, Institut f\"ur Angewandte Mathematik, 53115 Bonn\\
\em\normalsize
$^2$ Universit\"at  Bonn, Institut f\"ur Numerische Simulation, 53115 Bonn\\
\em\normalsize
$^3$ Humboldt-Universit\"at zu Berlin, Institut f\"ur Mathematik, 10099 Berlin}

\begin{document}
\maketitle

\begin{abstract}
 In variational models based on nonlinear elasticity, the elastic free-energy density plays a decisive role. Such energy density functions are typically assumed to be polyconvex and frame indifferent, to respect material symmetries, and to reproduce the linear elastic constants of the material. In this paper, we describe the construction of such functions for arbitrary elastic constants. \end{abstract}

\section{Introduction}
Variational models of nonlinear elasticity rely on the minimization of energy functionals of the form
\begin{eqnarray}\label{eq:elastgeneric}
\int_\Omega W(\nabla u)\,dx,
\end{eqnarray}
complemented by appropriate boundary conditions and lower-order terms representing applied forces. Here $\Omega\subseteq\R^n$ denotes the reference domain and $u:\Omega\to\R^n$ is the deformation. 
The free energy density $W:\R^{n\times n}\to\R\cup\{\infty\}$ is a decisive ingredient of the model and contains all material properties. In particular, existence of minimizers is typically obtained by the direct method, requiring coercivity and lower semicontinuity of the functional in \eqref{eq:elastgeneric}. While coercivity is often easily obtained from an appropriate growth condition on $W$ at large strains, lower semicontinuity is more subtle. With standard growth conditions it is equivalent to Morrey's quasiconvexity condition
(see, e.g., \cite{LectureNotes2,DacorognaBuch2008,BenesovaKruzik2017review,Rindler18}).
However, the latter is nonlocal and very difficult to verify in practice, and is not known to imply lower semicontinuity if the natural constraint $\det\nabla u>0$ is imposed. Therefore one resorts to the stronger notion of polyconvexity, introduced in \cite{ball-1977} as a sufficient criterion to ensure existence of minimizers in suitable Sobolev spaces for functionals of the form \eqref{eq:elastgeneric} under suitable assumptions matching the setting of finite elasticity.
The function $W$ is called {\em polyconvex} if there exists a
convex and lower semicontinuous
function $g:\R^{\tau(n)}\to\R\cup\{\infty\}$ such that $W(F)=g(T(F))$, where $T(F)$ is a vector composed of all minors of the matrix $F$. In particular, for $n=2$, one has $T(F)=(F,\text{det}(F))$ and for $n=3$, $T(F)=(F,\text{det}(F), \text{cof}(F))$.

In nonlinear elasticity,
a number of properties are usually required for $W$ (see, e.g., \cite{ball-1977,ciarlet1988three,Bhatta,Gurtin}), which we list below. These can be grouped in different classes: there are properties related to symmetry and normalization (items~\ref{itemframeinvariance}, \ref{itemmaterialsymm}, \ref{itemnormal}, \ref{itemnoninterpenetr}), to the measured linear properties of the material (item~\ref{itemlinearelasticity}),
and to convexity (item~\ref{itempolyconvex}).
\begin{enumerate}
\item\label{itempolyconvex} {\em Polyconvexity. } We assume that $W$ is polyconvex on $\R^{n\times n}$.
\item\label{itemframeinvariance} {\em Frame invariance. }As typical for finite elasticity, we assume that $W$ is frame invariant, i.e., 
\begin{equation}\label{eqframeinvariance}
W(Q\xi)=W(\xi)\text{\qquad for all\ }Q\in \SO(n)\text{\ and all\ }\xi\in \R^{n\times n}.
\end{equation}
\item\label{itemmaterialsymm} {\em Material symmetry. }Given the point group $P\subseteq \OO(n)$ of the reference lattice, $W$ should satisfy the material symmetry
\begin{eqnarray}\label{eq:materialsymm}
W(R^T\xi R)=W(\xi)\text{\qquad for all \ }R\in P \text{\ and all\ }\xi\in\R^{n\times n}. 
\end{eqnarray}
\item\label{itemnormal}{\em Normalization. }We assume that $W$ is minimized at $\SO(n)$ with $0=\min\, W=W(\text{Id})$, and $W^{-1}(\{0\})=\SO(n)$.
\item\label{itemlinearelasticity} {\em Linearization, smoothness and elastic constants. }The elastic properties of a material are typically given in terms of the linear elasticity tensor $\mathbb{C}$. This means that for $\eps\in\R^{n\times n}_{\text{sym}}$ we have
\begin{eqnarray}\label{eq:linearization}
W(\text{Id}+\eps)&=& W(\text{Id})+DW(\text{Id}):\eps+\frac{1}{2}\sum_{i,j,k,\ell}\mathbb{C}_{ijk\ell}\eps_{ij}\eps_{k\ell}+o(|\eps|^2)\nonumber\\
&=& \frac{1}{2}\sum_{i,j,k,\ell}\mathbb{C}_{ijk\ell}\eps_{ij}\eps_{k\ell}+o(|\eps|^2)
\end{eqnarray}
as $\eps\to 0$, where the second line follows from the normalization~\ref{itemnormal}. For this relation, we also require that $W$ is smooth enough to perform this Taylor expansion. 
\item\label{itemnoninterpenetr}
{\em Orientation preservation. } We optionally incorporate  non-interpenetration conditions of the form $W(F)\to\infty$ as $\det F\to0$ and $W(F)=\infty$ if $\det F\leq 0$.
\end{enumerate}
The search for polyconvex energy densities satisfying the above conditions has a long tradition in the literature and we refer to \cite{ContiLenzRumpfVerhuelsdonkZwicknagl2023-SMS} for an extended  discussion. There are two main approaches. On the one hand, explicit constructions of polyconvex energy densities by appropriate superposition of (polyconvex) building blocks have been derived in the literature and allow one to incorporate material symmetry properties, e.g., in terms of structural tensors (see, e.g., \cite{schroder2003invariant,Steigman2003,Kambouchev07,schroder2008anisotropic,conti-et-al:20,THAKOLKARAN2022105076,ContiLenzRumpfVerhuelsdonkZwicknagl2023-JMPS,kleinFernandezMartinNeff2022polyconvex,LINDEN2023105363}).
Typically, the requirement of polyconvexity of each building block leads to constraints on the set of attainable elastic constants that go beyond the natural requirement that the elasticity tensor be positive definite.
To the best of our knowledge, however, there is no construction available in the literature that allows for arbitrary elastic constants. \\
On the other hand, starting from the linearized elastic energy given in \eqref{eq:linearization}, one evaluates it on {\em nonlinear} strains, e.g.,
\begin{equation}\label{eqdefWzero}
W_0(\xi):= \frac18\C (\xi^T\xi-\Id):(\xi^T\xi-\Id),
\end{equation}
see also more general approaches in \cite{BertramBoehlkeSilvany}. This ansatz has been popular and has been used successfully in numerical simulations (see, e.g., \cite{li1999theory,aubry2003constrained,shchyglo2024efficient,HMLF:24}) and yields a function that satisfies the required symmetry and linearization properties but fails to be polyconvex (or even rank-one convex) away from a neighborhood of $\SO(n)$, see, e.g., \cite{ContiLenzRumpfVerhuelsdonkZwicknagl2023-SMS,BertramBoehlkeSilvany}. \\
In this paper, we will overcome this issue by using the function $W_0$ only in a neighborhood of $\SO(n)$, and an appropriate polyconvex extension elsewhere. The latter construction is inspired by \cite{ContiDolzmannKirchheimMueller2006} in a discrete setting.

\subsection{Main result}
Our main result is the following general existence result, which follows from the construction described in Section~\ref{sec:construction}, see~\eqref{eqWast} below. 
\begin{theorem}\label{theoexistence}
Let $P$ be a subgroup of $\OO(n)$, $n\ge2$, $\C:\R^{n\times n}\to\R^{n\times n}$ linear, symmetric, and such that for some $\tilde{c}>0$
\begin{equation}\label{eqCcoercive}
 \C \xi:\xi \ge \tilde{c}\,|\xi+\xi^T|^2, \hskip6mm \C(\xi-\xi^T)=0
\hskip4mm
\mbox{for all $\xi\in\R^{n\times n}$},
\end{equation}
and
\begin{equation}\label{eqCinvariances}
\C(R\xi R^T): (R\xi R^T)=\C\xi: \xi
\hskip4mm
\mbox{for all $\xi\in\R^{n\times n}$, $R\in P$}.
\end{equation}
Then the following two assertions hold:
\begin{enumerate}
\item\label{theoexistenceRn}
There is a polyconvex function $W\in C^\infty(\R^{n\times n};[0,\infty))$ such that with some $c>0$,
\begin{equation}\label{eqgrowth}
W(\xi)\ge c\, \dist^2(\xi,\SO(n)),\quad \min W= W(\Id)=0,\text{\quad}D^2W(\Id)=\C
\end{equation}
and 
\begin{equation}\label{eqWinvar}
W(QR^T\xi R)=W(\xi) \text{ for all $Q\in \SO(n)$, $R\in P$, $\xi\in\R^{n\times n}$}.
\end{equation}
\item\label{theoexistencedetp}
There is a polyconvex function 
$W:\R^{n\times n}\to[0,\infty]$ with 
$W\in C^\infty(\R^{n\times n}\cap\{\det>0\})$,
$W=\infty$ on $\{\det\le0\}$,
$W(\xi)\to\infty$ as $\det\xi\to0$ such that \eqref{eqgrowth} and \eqref{eqWinvar} hold.
\end{enumerate}
\end{theorem}
\begin{proof}
Assertion~\ref{theoexistenceRn} follows from Lemma~\ref{lemmaMrho} below using
any function $\psi:\R^{n\times n}\to\R$
with the properties in Lemma~\ref{lemmaasspsi}.

\sloppypar Assertion \ref{theoexistencedetp} follows from \ref{theoexistenceRn}
by fixing a  convex function $f_\mathrm{det}\in C^\infty((0,\infty);[0,\infty))$
with
$f_\mathrm{det}=0$ in a neighborhood of $1$ and
$\lim_{t\downarrow0} f_\mathrm{det}(t)=\infty$, setting $f_\mathrm{det}=\infty$ on $(-\infty,0]$, and then
considering $\xi\mapsto W(\xi)+f_\mathrm{det}(\det \xi)$. For example, one can take
$f_\mathrm{det}(t):=e^{-2/(1-2t)}/t$  on $(0,1/2)$, and zero on $[1/2,\infty)$.
\end{proof}

\section{Construction of the energy density \texorpdfstring{$W$}{W}}
\label{sec:construction}
We construct a polyconvex extension of $W_0$ (see \eqref{eqdefWzero}) outside a neighborhood of $\SO(n)$  in two steps.
First, in Section~\ref{secextension} we obtain a first extension, which is defined only implicitly (see Lemma~\ref{lemmaWpfromg}). 
This proves that $W_0$, restricted to a neighborhood of $\SO(n)$, can be seen as the restriction of a polyconvex function. However, at this point we do not have a good representation of this function.
Therefore in
Section~\ref{secsimplified} we show that it can be replaced by a simple
extension given by an explicit formula, with just two implicit parameters (Lemma~\ref{lemmaMrho}). The existence of the implicit extension of  Section~\ref{secextension} is used in a crucial way in proving polyconvexity of the new extension (see proof of Lemma~\ref{lemmaMrho}\ref{lemmaMrhoi}).

We introduce some notation that will be used throughout the text. We denote by $c$ generic positive constants that may change from expression to expression. For $\eps>0$, we set \begin{equation}\label{eqSoneps}
(\SO(n))_\eps:=\{\xi\in \R^{n\times n}: \dist(\xi, \SO(n))<\eps\}.
\end{equation}
For $\xi\in \R^{n\times n}$, we set 
\begin{eqnarray}\label{eq:d}
d(\xi):=\dist(\xi,\SO(n)).
\end{eqnarray}
\begin{remark}\label{remarkW0}
The function $W_0$ defined in \eqref{eqdefWzero} obeys \eqref{eqframeinvariance}, $W_0(\Id)=0$, and $D^2W_0(\Id)=\C$.
If $\C$ is strictly positive definite on symmetric matrices in the sense of~\eqref{eqCcoercive},
then there is a constant $c_W>0$ such that
\begin{equation}\label{eqdistOn}
 W_0(\xi)\ge c_W\, \dist^2(\xi,\OO(n))
\end{equation}
 and in particular
 $W_0(\xi)\ge c_W\, \dist^2(\xi,\SO(n))$
 for all $\xi\in \{\det >0\}$.
If $\C$ has the invariance in~\eqref{eqCinvariances}, then
$W_0$ has the invariance in~\eqref{eqWinvar}.
\end{remark}

\begin{lemma}\label{lemmaasspsi}
 There is a function
$\psi\in C^\infty(\R^{n\times n};[0,\infty))$ that is polyconvex,   has the invariance \eqref{eqWinvar},
obeys
$\psi^{-1}(0)=\SO(n)$
and, for some
$c_\psi'$, $c_\psi''>0$,
\begin{equation}\label{eqasspsi}
 \psi(\xi)\ge \frac{|\xi|^{4\vee n}}{c_\psi'}-c_\psi''
 \text{ for all }\xi\in\R^{n\times n}.
\end{equation}
\end{lemma}
\begin{proof}
There are many examples in the literature, indeed most examples of isotropic polyconvex energy densities with the appropriate growth would work.

To be specific, fix
an integer $\alpha\ge 2\vee (n/2)$
and a nondecreasing convex function $\phi\in C^\infty(\R;[0,\infty))$ such that
$\phi(t)\ge t-1$ pointwise and $\{\phi=0\}=(-\infty,0]$
(for example, $\phi(t)=t e^{-1/t}$ for $t>0$ will do).
We then construct $\psi$ by setting
\begin{equation}
\psi(\xi):= \bigl[\phi(|\xi|^2-n)\bigr]^{\alpha} + (\det \xi-1)^2.
\end{equation}
The function is smooth and isotropic, in particular it obeys~\eqref{eqWinvar}.

The first term is convex, being the composition of the convex function $\xi\mapsto |\xi|^2-n$ with the convex and nondecreasing functions $\phi$ and $s\mapsto s^\alpha$ (restricted to $s\ge0$). Therefore $\psi$ is polyconvex.

The condition $\psi(\xi)=0$ is equivalent to $|\xi|\le \sqrt n$ and $\det\xi=1$, and by the arithmetic-geometric mean inequality this is in turn equivalent to $\xi\in \SO(n)$.

For $|\xi|\ge 1+\sqrt n$,
using first \begin{equation*}
 |x|^\alpha\le 2^{\alpha-1} ( |x-y|^\alpha+|y|^\alpha)
\end{equation*}
with $x=|\xi|^2$ and $y=n+1$, and then
$t\le \phi(t)+1$, we obtain
\begin{equation*}\begin{split}
2^{1-\alpha} |\xi|^{4\vee n}\le
2^{1-\alpha} |\xi|^{2\alpha}\le& (|\xi|^2-n-1)^\alpha+(n+1)^\alpha
\\
\le& \big[\phi(|\xi|^2-n)\big]^\alpha+(n+1)^\alpha\le \psi(\xi)+(n+1)^\alpha.
\end{split}
\end{equation*}
If instead $|\xi|<1+\sqrt n$ then
$2^{1-\alpha} |\xi|^{4\vee n}\le(1+\sqrt n)^{2\alpha}$. This proves~\eqref{eqasspsi}.
\end{proof}

To combine $\psi$ with $W_0$ we use a softmax function which coincides with $\max\{x,y\}$ if $|x-y|\ge \rho$. The latter condition allows us to ensure that the modified function coincides with $W_0$ around $\SO(n)$.
\begin{lemma}\label{lemmaexistfrho}
For any $\rho\in(0,1]$ there is a function
  $f_\rho\in C^\infty(\R^2)$  such that
  \begin{equation}\label{eqpropfrho}\begin{split}
&   f_\rho(x,y)=x\text{ for  $x\ge y+\rho$}, \\
&f_\rho(x,y)=y\text{ for $y\ge x+\rho$}, \\
&\partial_x f_\rho\ge0,\hskip3mm \partial_yf_\rho\ge0,\\
&   f_\rho\text{ is convex.}
  \end{split}\end{equation}
\end{lemma}
\begin{remark}
We observe that \eqref{eqpropfrho} implies that \begin{equation}\label{eqfrhomax}
f_\rho(x,y)\ge x\vee y.
\end{equation}
To see \eqref{eqfrhomax}, it
suffices to use that $f_\rho(x,y)=x$ for $y\le x-\rho$, and then to infer by monotonicity that $f_\rho(x,y)\ge x$ for $y>x-\rho$. The other bound is analogous.
\end{remark}
\begin{proof}[Proof of Lemma \ref{lemmaexistfrho}]
It suffices to prove the assertion for $\rho=1$ and then to define $f_\rho(x,y):=\rho f_1(x/\rho, y/\rho)$.

To see that such a function $f_1$ exists, we fix a convex function $\varphi\in C^\infty(\R)$ such that $\varphi(t)=0$ for $t\le -1$ and $\varphi(t)=t$ for $t\ge 1$. This implies $0\le\varphi'\le 1$. We then construct $f_1$ by setting
\begin{equation}\label{eqdeff1}
 f_1(x,y)=\frac12 \left[ x+y+\varphi(x-y)+\varphi(y-x)\right].
\end{equation}
If $x\ge y+1$ we have $\varphi(x-y)=x-y$ and $\varphi(y-x)=0$, so that
$f_1(x,y)=x$; the other case is analogous. To see that $f_1$ is nondecreasing in each argument it suffices to compute
\begin{equation}
2 \partial_x f_1(x,y)=1 + \varphi'(x-y)-\varphi'(y-x)
\end{equation}
and use $\varphi'\in[0,1]$. Convexity follows from convexity of $\varphi$.
\end{proof}

\begin{remark}\label{remarkfrhopolynomial}
 A construction with $f_\rho\in C^k$, $k\ge2$, can be obtained using piecewise polynomials. To see this,
fix an even function $\theta\in C^{k-2}(\R;[0,\infty))$ which vanishes outside $(-1,1)$. One
scales it so that the integral is 1, and then integrates twice. For example, for $\theta(t)=\frac34 (1-t^2)_+\in C^0(\R)$ one obtains
\begin{equation}
 \varphi(t)=
 \begin{cases}0, &\text{ if } t\le -1,\\
  \frac{1}{16} (t+1)^3(3-t) , & \text{ if } -1<t<1,\\
  t, &\text{ if } t\ge 1,
 \end{cases}
\end{equation}
which is $C^2$; the function $f_\rho$ constructed via~\eqref{eqdeff1} is then also $C^2$.
Starting from $(1-t^2)_+^{k-1}$ gives a piecewise polynomial in $C^k$; starting from $e^{-1/(1-t^2)}$ a smooth function.
For each of these examples one can then use
$\phi(t):=\varphi(t-1)$ in  Lemma~\ref{lemmaasspsi}.
\end{remark}
\def\no{
\begin{verbatim}
 f2[x_] := 3/4 (1 - x^2);
 f1[x_] := Integrate[f2[t], {t, -1, x}];
 f[x_] := Integrate[f1[t], {t, -1, x}]
 Plot[f[x], {x, -1, 1}]
 {f[-1], f1[-1], f2[-1]}
 {f[1], f1[1], f2[1]}
 Simplify[f[x]]
\end{verbatim}}

We shall show below (see in particular Lemma~\ref{lemmaMrho}) that, for a suitable choice of $M$ and $\rho$, the function
\begin{equation}\label{eqWast}
 W_*:=f_\rho(W_0, M\psi-2\rho)
\end{equation}
has the required properties.
\begin{remark}
The function $W_0$ is a polynomial.
 The function $\psi$ can also be chosen to be a polynomial, for example,
if $n=2$ or $n=3$ one can take
\begin{equation}\label{eqdefhatpsi}
 \hat\psi(\xi):=|\xi-\cof\xi|^4+(\det\xi-1)^2.
\end{equation}
This is a polynomial of degree $4$ or $8$, respectively, is isotropic and polyconvex. If $\hat\psi(\xi)=0$ then $\det\xi=1$ and $\xi=\cof\xi$, which means $\xi\in\SO(n)$. For the growth, let $\lambda$ be the largest singular value of $\xi$ (that is, the operator norm). Then
$|\xi-\cof\xi|\ge |\lambda - \det \xi/\lambda|$. In particular, if $\det\xi\le \frac 12\lambda^2$  then the first summand in
\eqref{eqdefhatpsi} is larger than $(\lambda/2)^4$;
if instead $\det\xi\ge \frac12\lambda^2$ then the second one
controls $\lambda^4$.

In Lemma~\ref{lemmaexistfrho}
we chose the function $f_\rho$ to be smooth, so that $W_*\in C^\infty$. In many situations it is sufficient to have $C^k$ regularity, for some $k\ge 2$. Then it is possible  to choose $f_\rho$ to be a simple piecewise polynomial (see Remark~\ref{remarkfrhopolynomial}), with no change in the proof. 
The constant $\rho$ can be chosen to have any value in $(0,1]$.
However, we do not have an explicit value for the constant $M$. It depends among other things on the values $\eta$ and $\delta$ from Lemma~\ref{lemmagfromE}. \end{remark}

    \section{Construction of a polyconvex extension}
\label{secextension}
In this section we show that there is a polyconvex function that coincides with $W_0$ in a neighborhood of $\SO(n)$. The procedure is general and only uses the growth of $W_0$ (see \eqref{eqdefWzero}) around the minimum, it is a variant of the method used (in a discrete setting) in \cite{ContiDolzmannKirchheimMueller2006}.

The key idea is that if a function $E\in C^2((\SO(n))_\eps)$ is minimized on $\SO(n)$ and grows quadratically around its minimum, then its Hessian at $\Id$ is strictly positive definite on symmetric matrices, and vanishes on skew-symmetric ones. In turn, $D^2\det$ is strictly positive definite on skew-symmetric matrices. 
To see this, for $S$ skew we write
\begin{equation*}
 (\det(\Id+S))^2=\det((\Id+S)^T(\Id+S))=\det(\Id-S^2)=1-\Tr S^2+O(|S|^4).
\end{equation*}
Since $S=-S^T$, we have $\Tr S^2=\sum S_{ij}S_{ji}=-|S|^2$,
so that $\det(\Id+S)=1+\frac12|S|^2+O(|S|^4)$. A nonlinear version of this statement is given in~\eqref{eqdefFG1} below.
However, $D^2\det$ is not positive definite on symmetric matrices, as the example $\det(\diag(1+t,1-t))=1-t^2$ shows.
Combining the convexity of $E$ in the symmetric directions with the convexity of $\det$ in the skew-symmetric ones,
for $\eta>0$ sufficiently small we have that $E+\eta\det$ is strictly convex in a neighborhood of the identity. If $E$ is invariant under rotations, the same holds in a neighborhood of any point of $\SO(n)$. To obtain local convexity (see~\eqref{eqggrowth}) one then needs to appropriately use the curvature of $\SO(n)$.

We start from the behavior of $\det$ around $\SO(n)$. The first assertion is a simple computation of the Taylor series of $\det$ on points of $\SO(n)$ that will be repeatedly used below. The second one makes the expansion quantitative, on bounded subsets of $\R^{n\times n}$.
\begin{lemma}\label{lemmason}
\begin{enumerate}
\item\label{lemmasona}
 For $F'$, $G'\in \SO(n)$ one has
 \begin{equation}\label{eqdefFG1}
  \det F'=\det G' + \cof G':(F'-G')+\frac12 |F'-G'|^2.
 \end{equation}
 \item\label{lemmasonb}
 For every $K>\sqrt n$ there is $c_1=c_1(K,n)>0$ such that for $F,G\in \R^{n\times n}$ with $|F|\le K$ and  $|G|\le K$, one has
 \begin{equation}\label{eqestdetfdetg}
  \det F\ge \det G + \cof G:(F-G)+\frac18 |F-G|^2-c_1 d^2(F)-c_1d^2(G),
 \end{equation}
with the function $d$ defined in \eqref{eq:d}.
\end{enumerate}
\end{lemma}
\begin{proof}
Assertion \ref{lemmasona} is obtained by inserting $1=\det F'=\det G'$, $\cof G'=G'$,
 and $|F'-G'|^2=2|G'|^2-2F':G'$.
 
 For \ref{lemmasonb}, one picks $F'$, $G'\in\SO(n)$ such that $d(F)=|F-F'|$ and $d(G)=|G-G'|$. We observe that by Taylor expansion, as $D\det=\cof$,
 \begin{equation}\label{eqdefFdetFp}
 \begin{split}
  \det F\ge \det F'+(F-F'):\cof F'-\frac12 c_K^{\det} d^2(F),
\end{split} \end{equation}
 where $c_K^{\det}:=\sup \{|D^2\det(\xi)|: |\xi|\le K\}$. 
 Inserting in this expression the bound
\begin{eqnarray*}
 |(F-F'):(\cof F'-\cof G')|&\le& |F-F'|^2+\frac14|\cof F'-\cof G'|^2\\
 &=& |F-F'|^2+\frac14|F'-G'|^2,
\end{eqnarray*}
we obtain
  \begin{equation}\begin{split}\label{eq:detlb1}
  \det F   &\ge \det F'+(F-F'):\cof G'-(\frac12 c_K^{\det}+1) d^2(F) -\frac14|F'-G'|^2\\
&= \det G'+(F-G'):\cof G'-(\frac12 c_K^{\det}+1) d^2(F) +\frac14|F'-G'|^2 ,
\end{split} \end{equation}
where in the last step we used \eqref{eqdefFG1}. Similarly to \eqref{eqdefFdetFp}, we have
\begin{equation}\label{eq:detGub}
  \det G\le \det G'+(G-G'):\cof G'+\frac12 c_K^{\det} d^2(G).
 \end{equation}
Combining the last two bounds \eqref{eq:detlb1} and \eqref{eq:detGub}, we obtain
\begin{equation}\label{eqestG'insteadofG}
 \begin{split}
  \det F\ge&
  \det G+(F-G):\cof G' +\frac14|F'-G'|^2  \\
  & -(\frac12 c_K^{\det}+1) d^2(F)-\frac12  c_K^{\det}d^2(G).
 \end{split}
\end{equation}
By Young's inequality, and recalling that $c_K^{\det}=\sup\{|D\cof(\xi)| :\ |\xi|\leq K\}$, we get
\begin{equation}\label{eq:aux1}\begin{split}
(F-G):\cof G'\geq& (F-G):\cof G-|F-G||\cof G'-\cof G|\\
\geq& (F-G):\cof G-\frac{1}{16}|F-G|^2-4(c_K^{\det})^2|G-G'|^2.
\end{split}
\end{equation}
Using $(a+b+c)^2=(a+\gamma \frac b\gamma + \gamma \frac c\gamma)^2
\le (1+2\gamma^2)(a^2+(b^2+c^2)/\gamma^2)$ with $\gamma^2=1/6$ leads to
\begin{eqnarray}
\label{eq:aux2}|F'-G'|^2\geq \frac{3}{4}|F-G|^2-6|F-F'|^2-6|G-G'|^2. \end{eqnarray}
Inserting \eqref{eq:aux1} and \eqref{eq:aux2} into \eqref{eqestG'insteadofG} we obtain the assertion.
\end{proof}

\begin{lemma}\label{lemmagfromE}
Let $r\in(0,1]$, $c_E^l$, $c_E^u>0$,
$E\in C^2((\SO(n))_{r})$ with $|D^2E|\le c_E^u$  and
\begin{equation}\label{eqgrowthE}
\frac12 {c_E^l} d^2(\xi)\le E(\xi)\le \frac12 {c_E^u} d^2(\xi).
\end{equation}
Then
 there are $\eta>0$ and $\delta\in (0,r/2]$,
 both depending on $n$, $c_E^l$, $c_E^u$, $r$,
 and the modulus of continuity of $D^2E$,
 such that
 the function
 \begin{equation}
  g:= E+\eta \det
 \end{equation}
obeys
 \begin{equation}\label{eqggrowth}
  g(F)\ge g(G)+Dg(G):(F-G)+\frac \eta{16}|F-G|^2
 \end{equation}
for all $F,G\in (\SO(n))_\delta$.
This in particular implies that $D^2g\ge \eta/8$ in $(\SO(n))_\delta$,
in the sense that $D^2g(F)[\xi,\xi]\ge \frac{\eta}{8} |\xi|^2$ for $F\in (\SO(n))_\delta$.
\end{lemma}

\begin{proof}
{\em Step 1:  There is $\eta>0$ such that $D^2g(G')\ge \eta/4$ for all $G'\in \SO(n)$.}\\

Let $G'\in \SO(n)$, $F\in (\SO(n))_{r}$. Using \eqref{eqgrowthE} and  Lemma~\ref{lemmason}\ref{lemmasonb} with $K=\sqrt n+1$, there is some $c_1>0$ (depending only on $n$) such that
\begin{equation}\label{eq:secondderg1}
 g(F)\ge \frac12 {c_E^l} d^2(F)+\eta\det G'+\eta \cof G':(F-G') +\frac \eta8 |F-G'|^2-\eta c_1 d^2(F).
\end{equation}
Further, \eqref{eqgrowthE} implies $E(G')=0$ and $DE(G')=0$, so that $g(G')=\eta\det G'$ and $Dg(G')=\eta\cof G'$.
Choose $\eta>0$ such that $\eta c_1\le\frac12 c_E^l$. Then absorbing the last term on the 
right-hand side of \eqref{eq:secondderg1} into the first one, we obtain
\begin{equation}
 g(F)\ge g(G')+Dg(G'):(F-G') +\frac \eta8 |F-G'|^2,
\end{equation}
which implies that $D^2g(G')[\xi,\xi]\ge \frac \eta4|\xi|^2$ for all $\xi$, which we shorten to
$D^2g(G')\ge \frac \eta4$.\\

{\em Step 2: There is $\delta >0$ such that \eqref{eqggrowth} holds for all $F,G\in (\SO(n))_\delta$.}\\

As $g\in C^2$, by {\em Step 1} there is $\alpha\in (0,r/2]$ such that
$D^2g\ge \eta/8$ on $(\SO(n))_{2\alpha}$.
This implies that  \eqref{eqggrowth} holds whenever the segment $[F,G]:=\{F+t(G-F):\ t\in[0,1]\}$ is contained in $(\SO(n))_{2\alpha}$. We fix $\delta\in(0,\alpha]$ (the precise choice will be given below). Then for all $F,G\in (\SO(n))_\delta$ with $|F-G|\le\alpha$  we obtain for all $t\in[0,1]$ that $\dist(F+t(G-F),\SO(n))\leq \dist(F,\SO(n))+t|G-F|<2\alpha$, and hence the statement is proven in this case.

Let now $F$, $G\in(\SO(n))_{\delta}$ with  $|F-G|\ge\alpha$.
Since $DE$ vanishes on $\SO(n)$, the bound $|D^2E|\le c_E^u$
yields $|DE|(G)\le c_E^u\delta$, so that
\begin{equation}
 |E(G)|+|DE(G):(F-G)|\le \frac12 c_E^u\delta^2+c_E^u\delta(2\sqrt n+2\delta),
\end{equation}
which implies, since $\delta\le \alpha\leq r/2\leq 1/2$,
\begin{equation}\label{eq:aux4}
 E(F)\ge 0\ge E(G)+DE(G):(F-G)-\frac12 c_E^u\delta^2-c_E^u(2\sqrt n+1)\delta.
\end{equation}
By \eqref{eqestdetfdetg}, using that $|F-G|^2\geq \frac{1}{2}|F-G|^2+\frac{1}{2}\alpha^2$, 
\begin{equation}\label{eq:aux5}
 \det F\ge \det G + \cof G:(F-G)+\frac 1{16}|F-G|^2+\frac1{16}\alpha^2-2c_1\delta^2.
\end{equation}
Adding \eqref{eq:aux4} and $\eta$ times \eqref{eq:aux5} yields
\begin{equation}\begin{split}\label{eq:aux3}
 g(F)\ge& g(G) +Dg(G):(F-G)+\frac \eta{16}|F-G|^2\\
 &+\frac \eta{16}\alpha^2-2\eta c_1\delta^2-\frac12 c_E^u\delta^2-c_E^u(2\sqrt n+1)\delta.
\end{split}\end{equation}
We choose $\delta\in (0,\alpha]$ so small that the second row of \eqref{eq:aux3} is nonnegative, and obtain \eqref{eqggrowth}.
 \end{proof}
We are now in a position to construct a polyconvex extension of $E$, which we denote by $W_P$.

\begin{lemma}\label{lemmaWpfromg}
Let $E$, $g$, $\eta$ and $\delta\in (0,1/2]$ be as in Lemma~\ref{lemmagfromE}.
Then the  function
 $W_P:\R^{n\times n}\to\R$,
 \begin{equation}
  W_P(\xi):=\sup_{G\in (\SO(n))_\delta}\left(
  g(G)+Dg(G):(\xi-G)+\frac \eta{16}|\xi-G|^2-\eta\det\xi\right)
 \end{equation}
is polyconvex, coincides with $E$ in $(\SO(n))_\delta$, and 
satisfies
\begin{equation}\label{eqboundwp}
W_P(\xi)\le c_P (\delta^2+\dist^2(\xi,\SO(n)) + (-\det\xi)_+).
\end{equation}
Further, if $E$ obeys the invariances from \eqref{eqWinvar}, then so does $W_P$.
\end{lemma}
\begin{proof}
{\em Polyconvexity. }For every $G\in (\SO(n))_\delta$, the function $\xi\mapsto
g(G)+Dg(G):(\xi-G)+\frac \eta{16}|\xi-G|^2-\eta\det\xi$ is polyconvex, and hence $W_P$ is polyconvex as supremum of polyconvex functions.\\
{\em  $W_P$ equals $E$ in $(\SO(n))_\delta$. } On the one hand, by Lemma \ref{lemmagfromE}, $E\ge W_P$  on $(\SO(n))_{\delta}$. On the other hand, for $\xi\in (\SO(n))_{\delta}$ we can choose
$G=\xi$ to obtain  $W_P(\xi)\ge E(\xi)$.\\
{\em Proof of \eqref{eqboundwp}. }
For $G\in(\SO(n))_\delta$ and $\xi\in\R^{n\times n}$, we set
\begin{equation}\begin{split}
  &A_{G,\xi}:=g(G)+Dg(G):(\xi-G)+\frac \eta{16}|\xi-G|^2-\eta\det\xi \\
  &=E(G)+DE(G):(\xi-G)+\eta\left[\det G + \cof G:(\xi-G)+\frac 1{16}|\xi-G|^2-\det\xi\right].
  \end{split}
\end{equation}
We consider the cases  $|\xi|\le 2\sqrt n$ and $|\xi|> 2\sqrt n$ separately. 
Suppose first that $|\xi|\le 2\sqrt n$. Since $0<\delta\leq 1/2 <\sqrt{n}$, we have also for all $G\in (\SO(n))_\delta$ that $|G|<2\sqrt{n}$. We apply Lemma~\ref{lemmason}\ref{lemmasonb} with $K=2\sqrt{n}$ to $G$ and $F:=\xi$, and denote by $c_1=c_1(K,n)$ the corresponding constant.  Using that for $G\in (\SO(n))_\delta$, we have $E(G)\le \frac12 c_E^u \delta^2$ (see \eqref{eqgrowthE}) and $|DE(G)|\le c_E^u \delta$ (since $|D^2E|\leq c_E^u$), we obtain
\begin{equation}\begin{split}
A_{G,\xi}\le &\frac12 c_E^u \delta^2  +c_E^u\delta|\xi-G| -\frac {\eta}{16}|\xi-G|^2+\eta\left[ c_1 \dist^2(\xi,\SO(n))+c_1\delta^2\right].
\end{split}\end{equation}
Using that for any $a>0$ one has
$\delta|\xi-G|\le \frac{1}{4a} \delta^2+a|\xi-G|^2$, and choosing $a$ such that $c_E^ua\le \eta/16$, we conclude that for all $G\in (\SO(n))_\delta$,
\begin{equation}\begin{split}
A_{G,\xi}
\le& c\delta^2+c\dist^2(\xi,\SO(n)).
\end{split}\end{equation}
Taking the supremum over $G$ shows \eqref{eqboundwp} in this case.\\
 Suppose now that $|\xi|> 2\sqrt n$. Then
 $|\xi|\le 2\dist(\xi,\SO(n))$, and since $g$ and $Dg$ are bounded in $(\SO(n))_\delta$, we obtain
 \begin{equation}
  A_{G,\xi}\le c\dist^2(\xi,\SO(n))+ \eta (-\det \xi)_+  .
 \end{equation}
Taking the supremum over all $G$ proves \eqref{eqboundwp} also in this case.\\
{\em Invariances.} In order to prove the invariance, let
$\xi\in\R^{n\times n}$,
$Q\in \SO(n)$, $R\in P$. Let $\hat \xi:=QR^T\xi R$.
Then
\begin{equation}
 W_P(\hat\xi)=\sup_{\hat G\in (\SO(n))_\delta}\left(
  g(\hat G)+Dg(\hat G):(\hat\xi-\hat G)+\frac \eta{16}|\hat\xi-\hat G|^2-\eta\det\hat\xi\right).
\end{equation}
For any $\hat G$, pick
$G\in (\SO(n))_\delta$ with $\hat G=QR^TG R$.
The first term is invariant by assumption, the last two by the properties of $\SO(n)$. The invariance of the linear terms follows from invariance of $g$, which in turn follows from invariance of $E$.
Therefore $W_P(\hat \xi)=W_P(\xi)$.
\end{proof}

\section{Construction of the simplified extension}
\label{secsimplified}

\begin{lemma}\label{lemmaMrho}
Under the assumptions of Theorem~\ref{theoexistence},
let $W_0$ be as in~\eqref{eqdefWzero},
$\psi$ have the properties stated in Lemma~\ref{lemmaasspsi},
and $f_\rho$ be as in Lemma~\ref{lemmaexistfrho}.
There is $M>0$ such that for any $\rho\in (0,1]$
the function $W_*:\R^{n\times n}\to\R$
defined in~\eqref{eqWast}, namely,
\begin{equation}\label{eqWast2}
 W_*=f_\rho(W_0, M\psi-2\rho),
\end{equation}
has the following properties:
\begin{enumerate}
\item\label{lemmaMrhoi}  $W_*$ is polyconvex.
\item\label{lemmaMrhoii} $W_*\in C^\infty(\R^{n\times n};[0,\infty))$, and $W_*$ obeys the invariance~\eqref{eqWinvar}.
\item\label{lemmaMrhoW0} $W_*=W_0$ in a neighborhood of $\SO(n)$.
\item\label{lemmaMrhogrowth} 
There is a constant $c>0$ such that
 \begin{equation}\label{eqwstardist2}
  W_*(\xi)\ge c \, \dist^2(\xi,\SO(n)) \text{ for }\xi\in\R^{n\times n}.
 \end{equation}
\end{enumerate}
\end{lemma}

\begin{proof} We recall that $W_0$ was defined in~\eqref{eqdefWzero}, 
$\psi$ in Lemma~\ref{lemmaasspsi},
$f_\rho$ in Lemma~\ref{lemmaexistfrho}, and $W_*$ as in \eqref{eqWast2} with $M>0$ to be chosen below. \\
{\em Proof of \ref{lemmaMrhoii}.} The function $W_*$ is smooth, being the composition of smooth functions, and by~\eqref{eqfrhomax} it is nonnegative since $W_0\ge0$ everywhere. Further, it has the invariance~\eqref{eqWinvar} since $\psi$ and $W_0$ obey it.\\
{\em Proof of \ref{lemmaMrhoW0}. }
We claim that
for any $M>0$ and $\rho>0$
there is $\eps>0$ such that 
\begin{equation}\label{eqw1w0eps}
W_*=W_0 \text{  on }(\SO(n))_\eps.
\end{equation}
To see this, we recall that  $\psi=0$ on $\SO(n)$. Therefore there is $\eps>0$ such that in $(\SO(n))_\eps$, we have
$\psi\le \rho/M$, and hence
$W_0\ge 0\ge (M\psi-2\rho)+\rho$. Then \eqref{eqw1w0eps} follows from the first property in \eqref{eqpropfrho}.\\
{\em Proof of \ref{lemmaMrhogrowth}. }
In order to prove the growth condition \eqref{eqwstardist2} we use that $W_0$ satisfies the growth condition in \eqref{eqdistOn}.
We separate two cases. On $\{\det>0\}$ condition \eqref{eqfrhomax} implies
$W_*\ge W_0$ and we are done.
To treat $\{\det\le0\}$, let $\gamma:=\min\psi(\{\det\le0\})>0$. The minimum exists thanks to continuity and the growth conditions on $\psi$. For $M\ge M_0:=3/\gamma$
we have $M\psi-2\rho\ge1$ on $\{\det\le0\}$, so that
 using again~\eqref{eqdistOn} and ~\eqref{eqfrhomax},
\begin{equation}
 W_*(\xi)\ge (c_W\,\dist^2(\xi,\OO(n)))\vee 1
\ge c'\dist^2(\xi,\SO(n))
\end{equation}
and \eqref{eqwstardist2} follows.\\
{\em Proof of \ref{lemmaMrhoi}. }
We show that $W_*$ is polyconvex using the extension constructed in Section~\ref{secextension}. Precisely, we construct $g$ and $W_P$ using $E:=W_0|_{(\SO(n))_{1/2}}$
in Lemma~\ref{lemmagfromE} and Lemma~\ref{lemmaWpfromg}
(the assumptions are verified by Remark~\ref{remarkW0}).
This fixes $\delta$.
We recall that $W_P$ is polyconvex and agrees with $W_0$ in $(\SO(n))_\delta$.
We define
\begin{equation}
 W_2:=f_\rho(W_P, M\psi-2\rho).
\end{equation}
For any choice of $M$ and $\rho$ the function $W_2$ is polyconvex since $f_\rho$ is convex and nondecreasing in each argument, and $W_P$ and $\psi$ are polyconvex. 

It remains to show that for a suitable choice of $M$ one has
$W_*=W_2$ everywhere. 
We first claim that  there is $M>0$ such that for any $\rho\in (0,1]$ we have
\begin{equation}\label{eqMpsiWW}
 \xi\not\in (\SO(n))_\delta
\Longrightarrow
(W_0\vee W_P)(\xi)+3\rho  \le
M\psi(\xi) .
\end{equation}
In order to prove \eqref{eqMpsiWW}, we observe that
the definition of $W_0$ gives
\begin{equation}
 W_0(\xi)\le c\, \dist^2(\xi,\SO(n))+c|\xi|^4,
\end{equation}
and we recall that by Lemma~\ref{lemmaWpfromg}
\begin{equation}
 W_P(\xi)\le c+c \,\dist^2(\xi,\SO(n))+c|\xi|^n.
\end{equation}
Therefore, there are constants $c_a, c_b>0$ such that for all $\xi\in\R^{n\times n}$,
\begin{equation}\begin{split}\label{eqM0}
  (W_0\vee W_P)(\xi)+3
  &\le c + c \,\dist^2(\xi,\SO(n))+c|\xi|^{4\vee n}\le c_a+c_b|\xi|^{4\vee n}.
  \end{split}\end{equation}
Recall that by~\eqref{eqasspsi} in particular $\psi(\xi)\ge |\xi|^{4\vee n}/c_\psi'-c_\psi''$, and therefore for $M\ge M_1:=2 c_\psi' c_b$ we have
\begin{equation}\label{eqM1}
 c_a+c_b|\xi|^{4\vee n} \le c_a+
  \frac12 M\psi(\xi) +
c_b c_\psi' c_\psi''=c_d+
  \frac12 M\psi(\xi) ,
 \hskip5mm c_d:= c_a+c_b c_\psi' c_\psi''.
\end{equation}
By continuity of $\psi$ and the growth condition we have $\gamma_2:=\min \psi(\R^{n\times n}\setminus (\SO(n))_\delta)>0$. Thus for all $M\ge 2c_d/\gamma_2$, we have for all $\xi\not\in(\SO(n))_\delta$,
\begin{equation}\label{eqM2}
c_d\le \frac{c_d}{\gamma_2}\psi(\xi)\le
\frac12 M\psi(\xi).
\end{equation}
Therefore taking $M_2:=M_1\vee (2c_d/\gamma_2)$, combining \eqref{eqM0}, \eqref{eqM1} and \eqref{eqM2} we obtain that
for any $M\ge M_2$, 
and any $\xi\not\in(\SO(n))_\delta$,
\begin{equation*}
 (W_0\vee W_P)(\xi)+3\rho \le M\psi(\xi),  
 \end{equation*}
which concludes the proof of \eqref{eqMpsiWW}.
At this point we can choose $M:=M_0\vee M_2$.

We finally show that \eqref{eqMpsiWW} implies $W_*=W_2$. 
We recall that on $(\SO(n))_\delta$ we have
 $W_0=W_P$ and therefore
\[W_*=f_\rho(W_0,M\psi-2\rho)=f_\rho(W_P,M\psi-2\rho)=W_2.\] Assume now $\xi\not\in(\SO(n))_\delta$.
Then \eqref{eqMpsiWW}  implies
\begin{equation}
 M\psi(\xi)-2\rho \ge W_0(\xi)+\rho,
\end{equation}
and by \eqref{eqpropfrho} we obtain $W_*(\xi)=M\psi(\xi)-2\rho$. Analogously, 
\eqref{eqMpsiWW}  implies
\begin{equation}
 M\psi(\xi)-2\rho \ge W_P(\xi)+\rho
\end{equation}
which again by \eqref{eqpropfrho} gives $W_2(\xi)=M\psi(\xi)-2\rho$. 
Therefore $W_*=W_2$. This concludes the proof.
\end{proof}

\section*{Acknowledgements}
We are grateful to Martin Rumpf and Jan Verh\"ulsdonk for valuable discussions. 
This work was partially supported
by the Deutsche Forschungsgemeinschaft (DFG) through projects
211504053 -- CRC~1060,
539309657 -- CRC~1720, and under Germany’s Excellence Strategy The Berlin
Mathematics Research Center MATH+ (EXC-2046/1,
project 390685689) and the Hausdorff Center for Mathematics (EXC-2047/2, project 390685813).

\section*{Declarations}
The authors declare to have no competing interests. No data was generated in preparing this work. No LLM was used in conceiving and writing this work, a final check was done with Claude Fable 5.2 and resulted in a correction in the proof of Lemma~\ref{lemmaasspsi}, fixes of typos, and some improvements in the formulation.

\addcontentsline{toc}{section}{References}

\bibliographystyle{alpha-noname}
\bibliography{needles}
\end{document}